\documentclass[11pt,a4paper]{article}
\usepackage[margin=25mm]{geometry}
\usepackage[T1]{fontenc}
\usepackage{lmodern}
\usepackage{amsmath,amsfonts,amssymb,amsthm,mathtools}
\usepackage[numbers,sort&compress]{natbib}
\usepackage{graphicx,enumitem,placeins,needspace,float}
\usepackage[font=small,labelfont=bf]{caption}
\usepackage{microtype}
\usepackage[hidelinks]{hyperref}
\hypersetup{
 pdftitle={Stochastic Linear-Quadratic Control with Interval Constraints},
 pdfauthor={Linyu Miao and Lihua Bai},
 pdfsubject={Stochastic optimal control with interval constraints},
 pdfkeywords={stochastic LQ control, interval constraints, HJB equation, threshold curves, degenerate diffusion}
}
\numberwithin{equation}{section}
\newtheorem{thm}{Theorem}[section]
\newtheorem{lem}[thm]{Lemma}
\newtheorem{prop}[thm]{Proposition}
\theoremstyle{definition}
\newtheorem{defn}[thm]{Definition}
\newtheorem{assum}[thm]{Assumption}
\newtheorem{rem}[thm]{Remark}
\newtheorem{example}[thm]{Example}
\newenvironment{keywords}{\par\smallskip\noindent\small\textbf{Keywords.}\ }{\par}
\newenvironment{MSCcodes}{\par\smallskip\noindent\small\textbf{Mathematics Subject Classification.}\ }{\par}
\newcommand{\email}[1]{\href{mailto:#1}{\nolinkurl{#1}}}
\newcommand{\R}{\mathbb R}
\newcommand{\E}{\mathbb E}
\newcommand{\dd}{\,\mathrm d}
\newcommand{\ind}{\boldsymbol 1}
\newcommand{\Proj}{\operatorname{Proj}}
\newcommand{\cM}{\mathcal M}
\newcommand{\cI}{\mathcal I}
\newcommand{\cB}{\mathcal B}
\newcommand{\loc}{\mathrm{loc}}

\allowdisplaybreaks[2]

\title{Stochastic Linear--Quadratic Control\\with Interval Constraints}
\author{Linyu Miao\thanks{School of Mathematical Sciences,
Nankai University (\email{mly202210@126.com}).}
\and Lihua Bai\thanks{School of Mathematical Sciences, Nankai University
(\mbox{\email{lhbai@nankai.edu.cn}}; corresponding author).}}
\date{}
\begin{document}
\maketitle

\begin{abstract}
	This paper studies a one-dimensional stochastic linear--quadratic (LQ)
	optimal control problem in which the scalar control is constrained to a
	time-dependent interval. In contrast to the classical unconstrained and
	cone-constrained cases, bounded interval constraints generally destroy
	the quadratic structure of the value function, rendering standard
	Riccati-based methods inapplicable. To overcome this difficulty, we
	develop a direct analytical approach combining regularity analysis of
	the associated degenerate equations with free-boundary analysis.
	For control-dependent diffusion, we establish the regularity of the
	value function even when the control interval contains a
	diffusion-cancelling control, and determine the corresponding degenerate
	curve explicitly. We then prove the existence of two continuous,
	nonintersecting threshold curves that partition the state--time domain
	into three regions. Between these curves, the unique optimal feedback
	control varies continuously and strictly monotonically between the
	control bounds; outside, it equals the corresponding endpoint.
	When the diffusion is uncontrolled and uniformly nondegenerate, we
	derive an explicit threshold curve and prove that bang--bang control
	is optimal. Finally, numerical examples show that relaxing the model
	assumptions can produce more complex and varied threshold configurations.
\end{abstract}

\section{Introduction}\label{sec:introduction}
The stochastic linear--quadratic (LQ) optimal control problem is one of the
cornerstones of modern control theory. In its classical unconstrained
form, the problem exhibits a remarkably elegant structure: the value
function is quadratic in the state variable, and the optimal control is a
linear state-feedback control law obtained via Riccati equations; see, for
instance, \cite{Pham2009,ZhouXY1999} and the recent survey
\cite{SunYong2023}. The framework has led to extensive theoretical work
and diverse applications, including those in
\cite{chen2001stochastic,zhou2000portfolio,lim2002mean,yao2001stochastic}.

However, the unconstrained formulation typically neglects intrinsic
physical or regulatory limitations on the control. In many real systems,
it is neither realistic nor admissible to allow arbitrarily large control
actions. For example, in temperature regulation the heating or cooling
power is bounded by device capacity; in portfolio selection, leverage and
short-selling are restricted by market regulation and risk management;
and in reinsurance, the retention proportion must lie between zero and
one. In unconstrained stochastic LQ models driven by Brownian noise, the
theoretically optimal linear feedback control can grow without bound as the state
fluctuates, leading to control levels that are physically unattainable or
economically unacceptable. To align theoretical models with practical
requirements, an extensive literature on constrained stochastic control
has emerged.

\noindent\textbf{Constrained stochastic LQ control.}
A first major line of research focuses on cone-type constraints
$u(t)\in\mathcal K$, where $\mathcal K$ is a closed convex cone.
Positive scaling preserves the constraint, allowing the value function
and optimal feedback control to retain a homogeneous, often piecewise-quadratic
and piecewise-linear structure. Li, Zhou, and Lim
\cite{LiZhouLim2002} analyzed dynamic mean--variance portfolio selection
under no-shorting constraints and obtained explicit feedback controls
through two Riccati equations. Chen and Zhou \cite{ChenZhou2004} studied
stochastic LQ control with conic constraints on an infinite time horizon.
Hu and Zhou \cite{HuZhou2005} developed a systematic framework with random
coefficients, and Hu, Shi, and Xu \cite{HuShiXu2022} extended the analysis
to regime-switching models. Related developments for jump-diffusion and
infinite-horizon settings can be found in
\cite{dong2018randomjump,pu2021infinite}. More recently, Hu, Shi, and Xu
\cite{HuShiXu2026Homogeneous} extended this approach to stochastic
homogeneous systems beyond the LQ setting.
Another tractable class was studied by Wu et al.\ \cite{WuEtAl2020}, who
considered state-dependent constraints of the form
$H(t)u(t)\le d(t)|x(t)|$ and derived optimal feedback controls through two Riccati
equations. However, the Riccati-based method applicable to both the cone and state-dependent linear
constraints mentioned above is fundamentally tied to the geometry of a set emanating from
the origin. As a result, it cannot be directly applied to general closed-interval constraints.
 
For the closed-interval restrictions, the martingale-duality approach
offers a viable route. For example, Labb\'e and Heunis
\cite{LabbeHeunis2007} established existence and primal--dual optimality
relations for mean--variance portfolio optimization under closed convex
constraints. Dela Vega and Zheng \cite{DelaVegaZheng2023} treated
multidimensional nonsmooth linear convex stochastic control with a
nonempty closed convex control set.
These duality results characterize optimality through primal and dual
processes. Determining the number and arrangement of the control regions
for the bounded-interval problem studied here requires further analysis.

\noindent\textbf{Interval constraints and technical challenges.}
In many applications, the natural constraint for the control variable is
an interval $[\underline u(s),\bar u(s)]$. 
From the viewpoint of dynamic programming, the associated
Hamilton--Jacobi--Bellman (HJB) equation becomes a fully nonlinear
partial differential equation with a pointwise minimization over
$[\underline u(s),\bar u(s)]$. The minimizer can lie either at an interior
point of the interval or at one of its endpoints. Determining where the
control attains the bounds leads naturally to a free-boundary problem
in the state--time domain. In particular, it is necessary to establish
how many threshold curves exist and whether further alternating regions
of interior and endpoint control can occur. Moreover, allowing a control that cancels
the diffusion further complicates the analysis, since uniform parabolicity of the HJB equation may fail.  

\noindent\textbf{Main contributions.}
Motivated by these observations, we revisit the stochastic LQ problem in
a one-dimensional setting with a scalar control and deterministic
coefficients. The control is constrained to a bounded time-dependent
interval $u(s)\in[\underline u(s),\bar u(s)]$, and the cost is a quadratic
terminal loss. While this framework is more restricted than a fully
general multidimensional model, it already captures many practical problems and, as we
show, demands tools beyond classical Riccati theory.
\begin{enumerate}[label=(\roman*),leftmargin=*]
\item For control-dependent diffusion, we prove that the value function
is globally $C^{1,2}$ when the diffusion-cancelling control lies outside
$[\underline u(s),\bar u(s)]$. When the
diffusion-cancelling control lies in $[\underline u(s),\bar u(s)]$, we explicitly identify the degenerate
curve, on which the diffusion coefficient under the optimal control
vanishes. If this control lies strictly inside the interval, the value
function remains globally $C^{1,2}$ despite the degeneracy and is even
spatially $C^\infty$ near the degenerate curve. If this control is an
endpoint, the value function is continuously differentiable in state
and $C^{1,2}$ away from the curve, with distinct one-sided second
derivatives on the curve.

\item We characterize the optimal feedback control by two continuous,
nonintersecting threshold curves. Between these curves, the unique
optimal feedback control varies continuously and strictly monotonically
from $\underline u(s)$ to $\bar u(s)$ as the state increases; outside,
it equals the corresponding endpoint. No additional alternating
control regions occur.

\item When the diffusion is uncontrolled and uniformly nondegenerate,
we determine the threshold curve explicitly. The optimal control is bang--bang: it equals one
endpoint on one side of the curve and the other endpoint on the other side.
\end{enumerate}

Numerical examples illustrate the threshold curves and show that
projecting the unconstrained LQ feedback control need not yield an
optimal control. Further examples show that relaxing the model
assumptions can produce more complex and varied threshold configurations.

The remainder of the paper is organized as follows.
Section~\ref{sec:model} formulates the problem and establishes common
estimates for the homogeneous model. Section~\ref{sec:strategy} determines the optimal strategy for the three
interval configurations and studies the value function and optimal trajectories
at the degenerate curve.
Section~\ref{sec:additive} treats uncontrolled diffusion,
including a deterministic example.
Section~\ref{sec:affine-reduction} extends the results to the general affine model.
Section~\ref{sec:numerics} presents numerical comparisons and illustrates
the effects of additional terms in the dynamics and cost.
Proofs of the auxiliary results are collected in the appendices.

\section{Problem formulation}\label{sec:model}
Fix $T>0$. Let $(\Omega,\mathcal F,\mathbb F,\mathbb P)$ be a complete
filtered probability space carrying a one-dimensional Brownian motion
$W$, with $\mathbb F$ its augmented natural filtration.
For an initial condition $(t,x)\in[0,T]\times\R$, consider
\begin{equation}\label{eq:affine-state}
 \mathrm dX_s^u=[a(s)X_s^u+b(s)u(s)+c(s)]\dd s
       +[\sigma(s)u(s)+\gamma(s)]\dd W_s,\qquad X_t^u=x.
\end{equation}
Here $X_s^u\in\R$ is the state and $u$ is the control process,
constrained to the interval
\[
 u(s)\in[\underline u(s),\bar u(s)],\qquad
 \underline u(s)<\bar u(s),\qquad t\le s\le T.
\]
The coefficients $a,b,c,\sigma,\gamma$ and the endpoints
$\underline u,\bar u$ are deterministic continuous functions on $[0,T]$.
Given a target $d\in\R$, the performance of a control $u$ is measured
by the quadratic cost functional
\[
 J(t,x;u)=\frac12\E\bigl[(X_T^u-d)^2\mid X_t^u=x\bigr].
\]
The conditioning denotes initialization at $X_t^u=x$; it is omitted
in estimates when the initial condition has been fixed.

\noindent\textit{Remark.}
The model above excludes the state term in the diffusion and the
running cost appearing in the general stochastic LQ formulation
\cite{ZhouXY1999}. Subsection~\ref{sec:extensions} gives examples in which these additional
terms cause the feedback control to leave a control bound and return to
it as the state increases.

\begin{defn}[Admissible controls]\label{def:admissible}
For an initial condition $(t,x)$, the set $\mathcal U[t,T]$ consists
of all $\mathbb F$-progressively measurable processes
$u:[t,T]\times\Omega\to\R$ taking values in
$[\underline u(s),\bar u(s)]$ for $\dd s\otimes\mathbb P$-almost every
$(s,\omega)$, such that SDE \eqref{eq:affine-state} has a unique strong solution $X^u$.
\end{defn}
The optimal control problem is to find $u^*\in\mathcal U[t,T]$
that minimizes $J(t,x;u)$. The associated value function is
\[
 V(t,x)=\inf_{u\in\mathcal U[t,T]}J(t,x;u).
\]

\noindent\textit{Notation.}
We write $r^+=\max\{r,0\}$,
$\Proj_{[a,b]}r=\min\{b,\max\{a,r\}\}$ for projection onto $[a,b]$,
and $\|Z\|_2=(\E|Z|^2)^{1/2}$.
The space $C^{1,1}$ and the parabolic H\"older spaces
$C^{\theta/2,\theta}$ and $C^{1+\theta/2,2+\theta}$ have their usual
meanings \cite{Lieberman1996};
$\loc$ restricts the property to compact subsets of the stated domain.

\subsection{The homogeneous model}\label{sec:controlled-model}
We first study the special case $a=c=\gamma=0$ and $d=0$ of
\eqref{eq:affine-state}; the affine model is treated in
Section~\ref{sec:affine-reduction}.
The state equation and value function become
\begin{equation}\label{eq:controlled-value-definition}
\begin{aligned}
 \mathrm dX_s^u&=b(s)u(s)\dd s+\sigma(s)u(s)\dd W_s,
       \qquad X_t^u=x,\\
 V(t,x)&=\inf_{u\in\mathcal U[t,T]}
       \frac12\E\bigl[(X_T^u)^2\mid X_t^u=x\bigr].
\end{aligned}
\end{equation}
Here $\mathcal U[t,T]$ is understood as in Definition~\ref{def:admissible}
for this state equation. The associated HJB equation is
\begin{equation}\label{eq:controlled-hjb}
 \begin{cases}
 v_t+\cB(t,v_x,v_{xx})=0,&0\le t<T,\quad x\in\R,\\
 v(T,x)=x^2/2,&x\in\R,
 \end{cases}
\end{equation}
where
\begin{equation}\label{eq:bellman-operator}
 \cB(t,p,A)=\min_{\underline u(t)\le u\le\bar u(t)}
       \left\{\frac{\sigma^2(t)u^2}{2}A+b(t)up\right\}.
\end{equation}
For $A>0$ and $\sigma(t)\ne0$, the quadratic in
\eqref{eq:bellman-operator} has the unconstrained minimizer
\begin{equation}\label{eq:hamiltonian-minimizer}
 u^\circ(t,p,A)=-\frac{b(t)p}{\sigma^2(t)A}.
\end{equation}
Its minimizer over $[\underline u(t),\bar u(t)]$ is
$\Proj_{[\underline u(t),\bar u(t)]}u^\circ(t,p,A)$.
Thus the ratio $V_x/V_{xx}$ determines the minimizing control wherever
$V_{xx}>0$.

\begin{assum}\label{ass:coeff}
	The following conditions are imposed throughout.
	\begin{enumerate}[
		label=(\roman*),
		leftmargin=*,
		topsep=0.3em,
		itemsep=0.2em,
		parsep=0pt
		]
		\item For some $\eta\in(0,1)$,
		$b,\sigma,\underline u,\bar u\in C^{1+\eta/2}([0,T])$.
		Both $b$ and $\sigma$ are nowhere zero on $[0,T]$.
		Without loss of generality, take $b<0$, reflecting the state if necessary.
		\item The control interval has one of the following configurations
		throughout $[0,T]$:
		\[
		\begin{array}{ll}
			\mathrm{(N)}&0<\underline u(t)<\bar u(t),\\[2pt]
			\mathrm{(E)}&\underline u(t)\equiv0<\bar u(t),\\[2pt]
			\mathrm{(S)}&\underline u(t)<0<\bar u(t).
		\end{array}
		\]
	\end{enumerate}
\end{assum}

A nonpositive interval is reduced to (N) or (E) by the simultaneous
reflection $(X,u)\mapsto(-X,-u)$.
Zero control cancels the diffusion in \eqref{eq:controlled-value-definition}.
Assumption~\ref{ass:coeff} applies throughout
Sections~\ref{sec:common}--\ref{sec:gluing}; each section specifies
(N), (E), or (S).

\subsection{Properties of the value function}\label{sec:common}
The following bounds apply to all three interval configurations.

\begin{prop}\label{prop:convexity}
Under Assumption~\ref{ass:coeff}, the value function $V$ is the unique
continuous viscosity solution of \eqref{eq:controlled-hjb} with at most
quadratic growth. For every $t\in[0,T]$, $V(t,\cdot)\in C^{1,1}(\R)$,
and $V_x$ is jointly continuous on $[0,T]\times\R$. With
$\Theta(t)=\int_t^T b(r)^2/\sigma(r)^2\dd r$, we have
\begin{equation}\label{lip}
 e^{-\Theta(t)}(y-x)\le V_x(t,y)-V_x(t,x)\le y-x\qquad(x<y),
\end{equation}
and hence
\begin{equation}\label{eq:second-derivative-bounds}
 e^{-\Theta(t)}\le V_{xx}(t,x)\le1
 \qquad\text{for almost every }x\in\R.
\end{equation}
\end{prop}

\begin{proof}
Put $Q_* = \max_{s\in[0,T]}\max\{|\underline u(s)|,|\bar u(s)|\}$.
The Burkholder--Davis--Gundy inequality gives, for every admissible $u$
and $k\ge2$,
\begin{equation}\label{eq:common-path-moments}
 \E\sup_{t\le s\le T}|X_s^u|^k
 \le C_k\left[|x|^k+\left(Q_*T\max_{[0,T]}|b|\right)^k
              +\left(Q_*^2T\max_{[0,T]}\sigma^2\right)^{k/2}\right].
\end{equation}
The state coefficients are uniformly Lipschitz in the state.
Together with \eqref{eq:common-path-moments}, dynamic
programming and viscosity comparison
(see \cite[Chapters IV--V]{FlemingSoner2006}) show that the value
function $V$ is the unique continuous viscosity solution of
\eqref{eq:controlled-hjb}, with at most quadratic growth.

Fix $0<\lambda<1$, $\varepsilon>0$, and choose controls $u_i$ with
$X_t^{u_i}=x_i$ and
$\frac12\E|X_T^{u_i}|^2\le V(t,x_i)+\varepsilon$, $i=1,2$.
The convexity of the control interval makes
$u_\lambda=\lambda u_1+(1-\lambda)u_2$ admissible. Linearity gives
\[
 X_s^{u_\lambda}=\lambda X_s^{u_1}+(1-\lambda)X_s^{u_2},\qquad
 X_t^{u_\lambda}=x_\lambda:=\lambda x_1+(1-\lambda)x_2.
\]
Put $D_s=X_s^{u_1}-X_s^{u_2}$ and $h(s)=u_1(s)-u_2(s)$. Then
\[
 \dd D_s=b(s)h(s)\dd s+\sigma(s)h(s)\dd W_s,\qquad D_t=x_1-x_2.
\]
It\^o's formula applied to $e^{-\Theta(s)}D_s^2$ yields
\begin{equation}\label{eq:difference-energy}
\begin{aligned}
 \E D_T^2&=e^{-\Theta(t)}(x_1-x_2)^2
 +\E\int_t^T e^{-\Theta(s)}\sigma^2(s)
       \left(h(s)+\frac{b(s)}{\sigma^2(s)}D_s\right)^2\dd s\\
 &\ge e^{-\Theta(t)}(x_1-x_2)^2.
\end{aligned}
\end{equation}
Expanding $|\lambda X_T^{u_1}+(1-\lambda)X_T^{u_2}|^2$, using
\eqref{eq:difference-energy}, and letting $\varepsilon\downarrow0$, we obtain
\[
 V(t,x_\lambda)\le\lambda V(t,x_1)+(1-\lambda)V(t,x_2)
 -\frac{e^{-\Theta(t)}}2\lambda(1-\lambda)(x_1-x_2)^2.
\]
Thus $V(t,\cdot)-e^{-\Theta(t)}x^2/2$ is convex. For each fixed control,
write
\[
 X_T^u=x+Z_u,\qquad
 Z_u=\int_t^T b(s)u(s)\dd s+\int_t^T\sigma(s)u(s)\dd W_s.
\]
Since $Z_u$ does not depend on $x$,
\[
 V(t,x)-x^2/2
 =\inf_{u\in\mathcal U[t,T]}\{x\E Z_u+\tfrac12\E Z_u^2\}
\]
is concave. The above convexity and concavity properties imply that
$V(t,\cdot)\in C^{1,1}$ and yield \eqref{lip} and
\eqref{eq:second-derivative-bounds}.
The upper bound in \eqref{lip} makes $V_x(t,\cdot)$ $1$-Lipschitz,
uniformly in $t$. Thus, for $h>0$,
\[
 \left|\frac{V(t,x+h)-V(t,x)}h-V_x(t,x)\right|
 \le\frac1h\int_0^h|V_x(t,x+r)-V_x(t,x)|\dd r
 \le\frac h2.
\]
Since $V$ is continuous, these difference quotients are jointly continuous. Their uniform convergence as $h\downarrow0$ proves joint continuity of $V_x$.

For two optimal controls with $x_1=x_2$, the same convex-combination
identity forces $\E D_T^2=0$. Equation~\eqref{eq:difference-energy}
then gives $h=-bD/\sigma^2$ almost everywhere. The resulting linear
SDE with $D_t=0$ has only the zero solution, so optimal controls are
unique up to $\dd s\otimes\mathbb P$-null sets.
\end{proof}

\Needspace{6\baselineskip}
\section{The optimal strategy}\label{sec:strategy}
\subsection{\texorpdfstring{Case (N) $\mathbf{0<\underline u(t)<\bar u(t)}$}{Case (N): positive control intervals}}\label{sec:noncancelling}
We establish classical regularity of $V$ and then determine the control
regions using \eqref{eq:hamiltonian-minimizer}.
Auxiliary proofs are in Appendices~\ref{app:inverse-regularity}
and~\ref{app:noncancelling-order}.

\begin{prop}\label{lem:noncancelling-regularity}
In case (N), $V\in C_{\loc}^{1+\theta/2,2+\theta}([0,T)\times\R)$
for some $\theta\in(0,1)$, and \eqref{eq:second-derivative-bounds}
holds pointwise.
\end{prop}
\begin{proof}
The operator \eqref{eq:bellman-operator} is concave in $(p,A)$ and
uniformly Lipschitz in $p$. Direct calculation gives, for $N\ge0$,
\[
 \begin{aligned}
 \tfrac12\min_{[0,T]}(\sigma^2\underline u^2)N
 \le\cB(t,p,A+N)&-\cB(t,p,A)
 \le\tfrac12\max_{[0,T]}(\sigma^2\bar u^2)N,\\
 |\cB(t,p,A)-\cB(s,p,A)|&\le C(|p|+|A|)|t-s|.
 \end{aligned}
\]
The Bellman interior estimate \cite{Wang1992} gives the stated
regularity of the viscosity solution $V$.
Continuity of $V_{xx}$ makes \eqref{eq:second-derivative-bounds} pointwise.
\end{proof}

Introduce the Legendre transform
\begin{equation}\label{eq:legendre}
 F(t,p)=\sup_x\{px-V(t,x)\}.
\end{equation}
The maximum is attained at $x=\cI(t,p)=(V_x(t,\cdot))^{-1}(p)$. For $r>0$, put
\[
 \begin{aligned}
 \cM(t,p,r)&=\max_{u\in[\underline u(t),\bar u(t)]}
       \left\{-b(t)up-\frac{\sigma^2(t)u^2}{2r}\right\},\\
 Q(t,p,r)&=\Proj_{[\underline u(t),\bar u(t)]}\frac{-b(t)pr}{\sigma^2(t)},
 \end{aligned}
\]
where $Q$ is the unique maximizer. Differentiating
$V_x(t,\cI(t,p))=p$ and \eqref{eq:legendre} gives
\begin{equation}\label{eq:inverse-bounds}
 \begin{gathered}
 F_p(t,p)=\cI(t,p),\qquad
 F_{pp}(t,p)=\cI_p(t,p)=\frac1{V_{xx}(t,\cI(t,p))},\\
 1\le\cI_p(t,p)\le e^{\Theta(t)}.
 \end{gathered}
\end{equation}
Joint continuity of $V_x$ and \eqref{lip} imply that $\cI$ is jointly
continuous on $[0,T]\times\R$, with $\cI(T,p)=p$.

Moreover, $\sup_p|\cI_p(t,p)-1|\le e^{\Theta(t)}-1$, so $\cI_p$
extends continuously to $t=T$ with value $1$.
The envelope identity $F_t=-V_t(t,\cI(t,p))$ and
\eqref{eq:controlled-hjb} yield
\begin{equation}\label{eq:dual}
 -F_t=\cM(t,p,F_{pp}),\qquad F(T,p)=p^2/2.
\end{equation}
Differentiation in $p$ gives
\begin{equation}\label{eq:inverse-pde}
 -\cI_t=\partial_p\cM(t,p,\cI_p),\qquad\cI(T,p)=p,
\end{equation}
initially in distributions, that is, after testing against smooth
compactly supported functions and integrating by parts.
The envelope derivatives are
\begin{equation}\label{eq:dual-derivatives}
 \cM_p=-bQ,\qquad \cM_r=\sigma^2Q^2/(2r^2).
\end{equation}
Both derivatives are locally Lipschitz in $(p,r)$ for $r>0$.

\begin{lem}\label{lem:inverse-regularity}
In case (N), for some $\theta'\in(0,1)$, 
$\cI\in C_{\loc}^{1+\theta'/2,2+\theta'}([0,T)\times\R)$.
In particular, $\cI_{pp}$ is continuous and \eqref{eq:inverse-pde} holds pointwise.
\end{lem}

By \eqref{lip}, $V_x(t,\cdot)$ is strictly increasing, with
$V_x(t,x)\to\pm\infty$ as $x\to\pm\infty$.
Hence there is a unique $s_0(t)$ satisfying $V_x(t,s_0(t))=0$, with
$s_0(T)=0$. In particular, $s_0(t)=\cI(t,0)$ is continuous. For $x\le s_0(t)$,
$u^\circ(t,V_x(t,x),V_{xx}(t,x))\le0$, so the minimizer is
$\underline u(t)$. The terminal condition gives
$u^\circ(T,x,1)=-b(T)x/\sigma^2(T)$, which crosses each control endpoint once. To show that these two crossings persist without
additional control regions, we study the spatial monotonicity of
$x\mapsto u^\circ(t,V_x(t,x),V_{xx}(t,x))$ on $x>s_0(t)$.

For $p=e^z>0$, the change of variables $x=\cI(t,p)$ parametrizes
precisely the states $x>s_0(t)$. Define
\begin{equation}\label{eq:rho-def}
 \rho(t,z)=p\cI_p(t,p)=\frac{V_x(t,x)}{V_{xx}(t,x)}
 =-\frac{\sigma^2(t)}{b(t)}u^\circ(t,V_x,V_{xx}).
\end{equation}
Using $\partial_z=p\partial_p$, direct calculation from
\eqref{eq:inverse-pde} gives, in distributions,
\begin{equation}\label{eq:rho-pde}
 -\rho_t=(\Phi(t,\rho))_{zz}+(\Phi(t,\rho))_z,\qquad \rho(T,z)=e^z,
\end{equation}
where
\[
 \Phi(t,\xi)=\cM(t,1,\xi)=
 \begin{cases}
 -b\underline u-\dfrac{\sigma^2\underline u^2}{2\xi},
   &0<\xi\le-\dfrac{\sigma^2\underline u}{b},\\[6pt]
 \dfrac{b^2\xi}{2\sigma^2},
   &-\dfrac{\sigma^2\underline u}{b}<\xi<-\dfrac{\sigma^2\bar u}{b},\\[6pt]
 -b\bar u-\dfrac{\sigma^2\bar u^2}{2\xi},
   &\xi\ge-\dfrac{\sigma^2\bar u}{b},
 \end{cases}
\]
with all coefficients evaluated at $t$.
Moreover, \eqref{eq:inverse-bounds} gives
\begin{equation}\label{eq:rho-class}
 e^z\le\rho(t,z)\le e^{\Theta(t)}e^z .
\end{equation}
The next lemma gives the strict spatial monotonicity of $\rho$.
\begin{lem}\label{lem:noncancelling-order}
	In case (N), $\rho$ in \eqref{eq:rho-def} satisfies \eqref{eq:rho-pde}
	in distributions and \eqref{eq:rho-class}, with
	$\rho_z\in C([0,T)\times\R)$. Moreover,
	\[
	\inf_K\rho_z>0
	\quad\text{for every compact rectangle }K\subset[0,T)\times\R.
	\]
\end{lem}

\begin{thm}\label{thm:three-regions}
In case (N) of Assumption~\ref{ass:coeff}, there exist two continuous
threshold curves $s_-,s_+:[0,T]\to\R$ satisfying
\[
 s_0(t)<s_-(t)<s_+(t)\quad(0\le t\le T),
\]
and the optimal feedback control is
\begin{equation}\label{eq:controlled-feedback}
 u^*(t,x)=
 \begin{cases}
 {\underline u}(t),&x\le s_-(t),\\
 u^\circ(t,V_x(t,x),V_{xx}(t,x)),&s_-(t)<x<s_+(t),\\
 {\bar u}(t),&x\ge s_+(t),
 \end{cases}
\end{equation}
where $s_0(t)$ is uniquely determined by $V_x(t,s_0(t))=0$ and $u^\circ$ is defined in \eqref{eq:hamiltonian-minimizer}.
\end{thm}

\begin{proof}

Classical regularity follows from Proposition~\ref{lem:noncancelling-regularity}.
By Lemma~\ref{lem:noncancelling-order},
$\rho_z$ is continuous and positive. Since
$\partial_z\cI(t,e^z)=\rho(t,z)$, differentiating \eqref{eq:rho-def} gives
\begin{equation}\label{eq:ratio-order}
 \left.\partial_x\bigl[u^\circ(t,V_x(t,x),V_{xx}(t,x))\bigr]
 \right|_{x=\cI(t,e^z)}
 =-\frac{b(t)}{\sigma^2(t)}\frac{\rho_z(t,z)}{\rho(t,z)}>0.
\end{equation}
By \eqref{eq:rho-class}, $\rho(t,\cdot)$ increases from zero to infinity.
Thus there are unique $z_-(t)<z_+(t)$ satisfying
\[
 \rho(t,z_-(t))=-\frac{\sigma^2(t)\underline u(t)}{b(t)},\qquad
 \rho(t,z_+(t))=-\frac{\sigma^2(t)\bar u(t)}{b(t)}.
\]
Strict monotonicity and joint continuity of $\rho$ imply continuity of
$z_\pm$. Set $s_\pm(t)=\cI(t,e^{z_\pm(t)})$; then
$s_0(t)<s_-(t)<s_+(t)$. Since $\Theta(T)=0$ and $\cI(T,p)=p$,
\eqref{eq:rho-class} gives continuous extensions to $T$, with
$s_-(T)=-\sigma^2(T)\underline u(T)/b(T)$ and
$s_+(T)=-\sigma^2(T)\bar u(T)/b(T)$.

By \eqref{eq:hamiltonian-minimizer}, the constrained minimizer is
\[
 u^*(t,x)=\Proj_{[\underline u(t),\bar u(t)]}
 u^\circ(t,V_x(t,x),V_{xx}(t,x)).
\]
This gives \eqref{eq:controlled-feedback} on $x>s_0(t)$.
For $x\le s_0(t)$,  $u^*(t,x)$ equals $\underline u(t)$ because
$V_x(t,x)\le0$. Lemma~\ref{lem:inverse-regularity} and
\eqref{eq:ratio-order}, together with constancy near $s_0(t)$, give
local Lipschitz continuity of $u^*$ in $x$, uniformly on compact subsets of
$[0,T)\times\R$. This local Lipschitz property, together with boundedness
of $u^*$, gives a unique strong solution of the state equation
\eqref{eq:controlled-value-definition} under $u^*$ on $[t,T]$.
By \eqref{lip} and joint continuity of $V_x$,
$|V_x(s,y)|\le C(1+|y|)$. Boundedness of $\sigma u^*$ and
\eqref{eq:common-path-moments} therefore make the stochastic integral
in It\^o's formula square integrable. For $t<r<T$, taking expectations gives
\[
 \E V(r,X^{u^*}_r)-V(t,x)
 =\E\int_t^r
 [V_s+b u^*V_x+\tfrac12\sigma^2(u^*)^2V_{xx}](s,X^{u^*}_s)\dd s=0.
\]
Quadratic growth and \eqref{eq:common-path-moments} allow $r\uparrow T$
by dominated convergence, giving $V(t,x)=\E[(X_T^{u^*})^2]/2$.
\end{proof}

\subsection{\texorpdfstring{Case (E) $\mathbf{\underline u(t)\equiv0<\bar u(t)}$}{Case (E): zero lower endpoint}}\label{sec:one-sided}
\label{sec:one-sided-inverse}
When zero control is admissible,
for $t\in[0,T]$ and $x\in\R$, we have
\begin{equation}\label{V^0bound}
	e^{-\Theta(t)}x^2/2\le V(t,x)\le x^2/2,\qquad V(t,0)=V_x(t,0)=0.
\end{equation}
The upper bound follows by choosing $u\equiv0$, which gives $X_s^0=x$.
The lower bound follows from \eqref{eq:difference-energy} with
$u_2\equiv0$ and $x_2=0$, after taking the infimum over $u_1$.
The identities at zero follow from these bounds and differentiability of
$V(t,\cdot)$.

Let $V^0$ and $V^\epsilon$ be the value functions in
\eqref{eq:controlled-value-definition} with controls restricted to
$[0,\bar u(s)]$ and $[\epsilon,\bar u(s)]$, respectively, where
$0<\epsilon<\min_{s\in[0,T]}\bar u(s)$.
Theorem~\ref{thm:three-regions} applies to each $V^\epsilon$.
We first establish convergence of $V^\epsilon$ and its derivatives,
and then determine the threshold curve for $[0,{\bar u}(s)]$.

\begin{prop}\label{prop:value-limit}
For $x\le0$, zero control is optimal and
\begin{equation}\label{eq:frozen}
 V^0(t,x)=x^2/2,\qquad u^0(t,x)=0.
\end{equation}
As $\epsilon\downarrow0$, $V^\epsilon(t,x)$ decreases to $V^0(t,x)$, with
\begin{equation}\label{eq:value-limit}
 0\le V^\epsilon(t,x)-V^0(t,x)\le C_T\epsilon(1+|x|)
 \quad(0\le t\le T,\ x\in\R),
\end{equation}
\begin{equation}\label{eq:first-derivative-limit}
 \sup_{[0,T]\times[-R,R]}|V_x^\epsilon(t,x)-V_x^0(t,x)|
 \le C_{T,R}\sqrt\epsilon\qquad(R<\infty).
\end{equation}
The constants are independent of sufficiently small $\epsilon$.

\end{prop}
\begin{proof}
For $x\le0$ and $u\ge0$, $b<0$ and Jensen's inequality give
\[
 \begin{gathered}
 \E X_T^u=x+\E\int_t^T b(s)u(s)\dd s\le x\le0,\\
 \E[(X_T^u)^2]\ge(\E X_T^u)^2\ge x^2.
 \end{gathered}
\]
Zero control attains equality. Inclusion of control sets gives
$V^0\le V^{\epsilon_1}\le V^{\epsilon_2}$ for
$0<\epsilon_1<\epsilon_2$.
For any admissible $u(s)\in[0,\bar u(s)]$, set $u^\epsilon(s)=\max\{u(s),\epsilon\}$
on the same Brownian space. With
$C_0=T\max_{[0,T]}|b|+\sqrt{T\max_{[0,T]}\sigma^2}$, the It\^o isometry gives
\begin{equation}\label{eq:uniform-terminal-moment}
 \begin{gathered}
 \|X_T^u\|_2,\ \|X_T^{u^\epsilon}\|_2
 \le |x|+C_0\max_{s\in[0,T]}\bar u(s),\\
 \|X_T^{u^\epsilon}-X_T^u\|_2\le C_0\epsilon.
 \end{gathered}
\end{equation}
Hence Cauchy--Schwarz yields
\[
 |J(t,x;u^\epsilon)-J(t,x;u)|
 \le C_0\epsilon(|x|+C_0\max_{s\in [0,T]}\bar u(s)).
\]
Taking the infimum over $u$ proves \eqref{eq:value-limit}.
By \eqref{lip}, $|\Delta_hV^a-V_x^a|\le h/2$ for
$a\in\{0,\epsilon\}$ and $0<h\le1$, where
$\Delta_hf(x)=[f(x+h)-f(x)]/h$.
For $|x|\le R$, the triangle inequality then gives
\[
 |V_x^\epsilon-V_x^0|
 \le h+\frac2h
 \sup_{[0,T]\times[-R-1,R+1]}|V^\epsilon-V^0|.
\]
Taking $h=\sqrt\epsilon$ proves \eqref{eq:first-derivative-limit}.
\end{proof}

\subsubsection{\texorpdfstring{Regularity for $x>0$}{Regularity for x>0}}\label{sec:positive-regularity}
On the positive half-line, the minimizing controls stay away from zero
on compact sets, yielding estimates uniform in $\epsilon$.

\begin{prop}\label{prop:full-derivative-convergence}\label{lem:ellipticity}
For every compact rectangle $K\subset[0,T)\times(0,\infty)$,
there are $\theta_K\in(0,1)$, $C_K$ and $\epsilon_K>0$ such that
\begin{equation}\label{eq:uniform-positive-schauder}
 \|V^\epsilon\|_{C^{1+\theta_K/2,2+\theta_K}(K)}\le C_K
 \quad(0<\epsilon<\epsilon_K).
\end{equation}
The limit $V^0$ has the same regularity and satisfies
$e^{-\Theta(t)}\le V^0_{xx}\le1$ on $[0,T)\times(0,\infty)$.
As $\epsilon\downarrow0$, the whole family satisfies
\[
 (V^\epsilon,V_x^\epsilon,V_{xx}^\epsilon,V_t^\epsilon)
 \longrightarrow(V^0,V_x^0,V_{xx}^0,V_t^0)
 \quad\text{uniformly on }K.
\]

\end{prop}
\begin{proof}
Let
\[
 K=[t_0,t_1]\times[x_1,x_2],\qquad
 K_1=[t_0,(t_1+T)/2]\times[x_1/2,x_2+1].
\]
By \eqref{lip} and $V_x^0(t,0)=0$,
$V_x^0(t,x)\ge e^{-\Theta(0)}x_1/2$ on $K_1$.
Choose $\epsilon_K>0$ so that \eqref{eq:first-derivative-limit} gives
\[
 \sup_{K_1}|V_x^\epsilon-V_x^0|\le\frac14e^{-\Theta(0)}x_1
 \qquad(0<\epsilon<\epsilon_K).
\]
Since $V_{xx}^\epsilon\le1$,
\[
 u^{*,\epsilon}=\Proj_{[\epsilon,\bar u(t)]}
 \frac{-bV_x^\epsilon}{\sigma^2V_{xx}^\epsilon}\ge2d_K,\qquad
 d_K=\frac12\min\left\{\min_{[0,T]}\bar u,
 \frac{e^{-\Theta(0)}x_1}{4}\min_{[0,T]}\frac{|b|}{\sigma^2}\right\}>0.
\]
Reduce $\epsilon_K$ to ensure $\epsilon_K<d_K$.
For $0<\epsilon<\epsilon_K$, $V^\epsilon$ solves the same local equation
\begin{equation}\label{eq:fixed-local-bellman}
 \begin{gathered}
 -V_t^\epsilon=\cB_K(t,V_x^\epsilon,V_{xx}^\epsilon)
 \quad\text{on }K_1,\\
 \cB_K(t,p,A)=\min_{d_K\le u\le\bar u(t)}
       \{bup+\tfrac12\sigma^2u^2A\}.
 \end{gathered}
\end{equation}
The operator is concave in $(p,A)$ and satisfies, for $A_1\le A_2$,
\[
 \begin{gathered}
 \begin{aligned}
 \frac{d_K^2}{2}\min_{[0,T]}\sigma^2\,(A_2-A_1)
 &\le\cB_K(t,p,A_2)-\cB_K(t,p,A_1)\\
 &\le\frac12\max_{[0,T]}(\sigma^2\bar u^2)(A_2-A_1),
 \end{aligned}\\
 |\cB_K(t,p,A)-\cB_K(t,q,A)|\le\max_{[0,T]}(|b|\bar u)|p-q|.
 \end{gathered}
\]
The coefficient and endpoint regularity in Assumption~\ref{ass:coeff}
also gives
\[
 |\cB_K(t,p,A)-\cB_K(s,p,A)|
 \le C_K|t-s|^{\eta/2}(|p|+|A|).
\]
All these constants, and $\sup_{K_1}|V^\epsilon|$ by
\eqref{eq:uniform-terminal-moment}, are independent of $\epsilon$.
The concave Bellman interior estimate \cite{Wang1992} therefore
gives \eqref{eq:uniform-positive-schauder}.

Compactness and Proposition~\ref{prop:value-limit} give the stated
regularity of $V^0$ and uniform convergence of
$(V^\epsilon,V_x^\epsilon,V_{xx}^\epsilon,V_t^\epsilon)$ on $K$.
The limiting minimizer in \eqref{eq:fixed-local-bellman} remains in
$[2d_K,\bar u(t)]$, so $V^0$ satisfies \eqref{eq:controlled-hjb} on $x>0$.
\end{proof}

We now use the Legendre transforms of $V^\epsilon$ and $V^0$ to study
the spatial monotonicity of the unconstrained minimizers.
For $a\in\{0,\epsilon\}$, define
\begin{equation}\label{eq:limit-inverse-definitions}
 \begin{gathered}
 \cI^a(t,p)=(V_x^a(t,\cdot))^{-1}(p),\qquad
 \rho^a(t,z)=e^z\cI_p^a(t,e^z),\\
 F^a(t,p)=p\cI^a(t,p)-V^a(t,\cI^a(t,p)).
 \end{gathered}
\end{equation}
By Proposition~\ref{prop:convexity}, $\cI^a(t,\cdot)$ is defined on $\R$;
$\cI^a(T,p)=p$ and $\rho^a(T,z)=e^z$.
Set
\begin{equation}\label{M0Q0}
	\begin{aligned}
		\cM^0(t,p,r)&=\max_{0\le u\le\bar u(t)}
		\left\{-b(t)up-\frac{\sigma^2(t)u^2}{2r}\right\},\quad r>0,\\
		Q^0(t,p,r)&=\Proj_{[0,\bar u(t)]}\frac{-b(t)pr}{\sigma^2(t)}.
	\end{aligned}
\end{equation}
Here $Q^0$ is the maximizer, and
\[
 \Phi^0(t,\xi)=\cM^0(t,1,\xi)=
 \begin{cases}
 \dfrac{b(t)^2\xi}{2\sigma(t)^2},
    &0<\xi\le-\dfrac{\sigma(t)^2\bar u(t)}{b(t)},\\[6pt]
 -b(t)\bar u(t)-\dfrac{\sigma(t)^2\bar u(t)^2}{2\xi},
    &\xi>-\dfrac{\sigma(t)^2\bar u(t)}{b(t)}.
 \end{cases}
\]

\begin{lem}\label{lem:inverse-limit}
For the transforms \eqref{eq:limit-inverse-definitions}, the following
statements hold as $\epsilon\downarrow0$.
\begin{enumerate}[label=(\roman*),leftmargin=*]
\item $(\cI^\epsilon,F^\epsilon)\to(\cI^0,F^0)$ uniformly on
$[0,T]\times[-P,P]$ for every $P<\infty$, and
\[
 \cI_p^\epsilon=F_{pp}^\epsilon\to\cI_p^0=F_{pp}^0
 \quad\text{locally uniformly on }[0,T)\times(0,\infty),
\]
\begin{equation}\label{eq:rho-degeneration-limit}
 (\rho^\epsilon,\rho^\epsilon_z)\to(\rho^0,\rho^0_z)
 \quad\text{locally uniformly on }[0,T)\times\R.
\end{equation}
Moreover, $F^0$ and $\cI^0$ satisfy
\eqref{eq:dual}--\eqref{eq:inverse-pde} with $\cM^0$ on $p>0$,
and $\rho^0$ solves, in distributions,
\begin{equation}\label{eq:limiting-rho-equation}
 \begin{gathered}
 -\rho_t^0=(\Phi^0(t,\rho^0))_{zz}+(\Phi^0(t,\rho^0))_z,
 \qquad \rho^0(T,z)=e^z.
 \end{gathered}
\end{equation}
\item $x\mapsto u^\circ(t,V_x^0(t,x),V_{xx}^0(t,x))$ has a
continuous, strictly positive spatial derivative on
$[0,T)\times(0,\infty)$, and
\begin{equation}\label{eq:limiting-ratio-order}
 e^{-\Theta(t)}\frac{-b(t)x}{\sigma^2(t)}
 \le u^\circ(t,V_x^0(t,x),V_{xx}^0(t,x))\le
 e^{\Theta(t)}\frac{-b(t)x}{\sigma^2(t)}.
\end{equation}
\end{enumerate}
\end{lem}
\begin{proof}
For the convergence statements in (i), it remains to prove
$\rho^\epsilon_z\to\rho^0_z$. The other convergences follow from
\eqref{lip}, Propositions~\ref{prop:value-limit}
and~\ref{prop:full-derivative-convergence}, and the transformation
\eqref{eq:limit-inverse-definitions} together with
$\cI_p^a=1/V_{xx}^a(t,\cI^a)$, $a\in\{0,\epsilon\}$.

To this end, fix $K_p=[t_0,t_1]\times[p_1,p_2]$ with $t_1<T$
and $0<p_1<p_2$. On a slightly larger rectangle in
$[0,T)\times(0,\infty)$, the argument of
Proposition~\ref{prop:full-derivative-convergence} shows that, for all
sufficiently small $\epsilon$, the maximizers coincide with $Q^0$ in
\eqref{M0Q0} and satisfy
\[
 Q^0(t,p,r)\ge\min\left\{\min_{[0,T]}\bar u,
 p\min_{[0,T]}\frac{|b|}{\sigma^2}\right\}>0,
 \qquad 1\le r\le e^{\Theta(0)}.
\]
By the convergence of $\cI^\epsilon$ and \eqref{lip}, the points
$(t,\cI^a(t,p))$ lie in a fixed
compact subset of $[0,T)\times(0,\infty)$. Hence
Proposition~\ref{prop:full-derivative-convergence} and
$\cI_p^a=1/V_{xx}^a(t,\cI^a)$ give uniform H\"older bounds for
$\cI_p^\epsilon$ there. The difference-quotient argument of
Appendix~\ref{app:inverse-regularity} gives, for some $\gamma\in(0,1)$,
\[
 \|\cI^\epsilon\|_{C^{1+\gamma/2,2+\gamma}(K_p)}\le C_{K_p},
\]
uniformly for small $\epsilon$.
Compactness and the convergence of $\cI^\epsilon$ identify the derivative limits and give
\[
 (\cI_t^\epsilon,\cI_{pp}^\epsilon)\longrightarrow
 (\cI_t^0,\cI_{pp}^0)
 \quad\text{locally uniformly on }[0,T)\times(0,\infty).
\]
In particular, 
\begin{equation}
	\rho_z^\epsilon=p\cI_p^\epsilon+p^2\cI_{pp}^\epsilon\to\rho_z^0  \quad\text{locally uniformly on }[0,T)\times\R,
\end{equation}
where $p=e^z$.
These limiting derivatives are continuous, and $\rho_z^0\ge0$ by
Lemma~\ref{lem:noncancelling-order}.

Passing to the limit in \eqref{eq:dual}--\eqref{eq:inverse-pde}
using these convergences gives the corresponding equations for $F^0$
and $\cI^0$ with $\cM^0$ on $p>0$. Combining this with
$\cM^0(t,p,r)=p\Phi^0(t,pr)$, we obtain \eqref{eq:limiting-rho-equation}
via the calculation leading to \eqref{eq:rho-pde}. This completes (i).

For (ii), \eqref{eq:rho-class} passes to the limit by (i). Since
\[
 \Phi_\xi^0(t,\xi)=\min\left\{\frac{b(t)^2}{2\sigma(t)^2},
                  \frac{\sigma(t)^2\bar u(t)^2}{2\xi^2}\right\}
\]
is uniformly positive and Lipschitz in $\xi$ on each compact subinterval
of $(0,\infty)$, uniformly in $t$, the strict-positivity argument in
Appendix~\ref{app:noncancelling-order} gives $\rho_z^0>0$.
Applying \eqref{eq:ratio-order} with $\cI^0,\rho^0$ gives
\[
 \left.\partial_x[u^\circ(t,V_x^0,V_{xx}^0)]\right|_{x=\cI^0(t,e^z)}
 =-\frac{b(t)}{\sigma^2(t)}\frac{\rho_z^0(t,z)}{\rho^0(t,z)}>0.
\]
Finally, \eqref{lip}, $V_x^0(t,0)=0$ and
$e^{-\Theta(t)}\le V_{xx}^0\le1$ yield \eqref{eq:limiting-ratio-order}.
\end{proof}

\subsubsection{\texorpdfstring{Regularity at $x=0$}{Regularity at x=0}}\label{sec:origin}

We next determine the derivatives of $V^0$ at zero and the regularity
of the feedback control
\begin{equation}\label{eq:one-sided-candidate}
 u^*(t,x)=
 \begin{cases}
 \Proj_{[0,\bar u(t)]}u^\circ(t,V_x^0(t,x),V_{xx}^0(t,x)),&x>0,\\
 0,&x\le0.
 \end{cases}
\end{equation}
For $x>0$, this feedback control minimizes \eqref{eq:bellman-operator}.

\Needspace{7\baselineskip}
\begin{prop}\label{prop:origin}
For the value function $V^0$ and feedback control \eqref{eq:one-sided-candidate}, the
following statements hold.
\begin{enumerate}[label=(\roman*),leftmargin=*,itemsep=4pt]
\item For every pair of integers $j\ge0$ and $N\ge1$, uniformly
for $t\in[0,T]$ as $x\downarrow0$,
\begin{equation}\label{eq:origin-asymptotics}
 \begin{aligned}
 &\partial_x^j\!\left[V^0(t,x)-\tfrac12e^{-\Theta(t)}x^2\right]=O(x^N),\\
 &V_t^0(t,x)=\frac{b(t)^2}{2\sigma(t)^2}e^{-\Theta(t)}x^2+O(x^N).
 \end{aligned}
\end{equation}

\item 
For every integer $N\ge1$, uniformly for $t\in[0,T]$ as $x\downarrow0$,
\begin{equation}\label{eq:feedback-origin}
 u^*(t,x)=\frac{-b(t)}{\sigma^2(t)}x+O(x^N),
 \qquad
 u_x^*(t,x)=\frac{-b(t)}{\sigma^2(t)}+O(x^N).
\end{equation}
Moreover, $u^*(t,x)$ is Lipschitz in $x$ on
a neighborhood of zero, uniformly for $t\in[0,T]$.
\end{enumerate}
\end{prop}
\begin{proof}

For sufficiently small $p_0>0$, the bound
$1\le F_{pp}^0\le e^{\Theta(0)}$ gives
\[
 0<Q^0(t,p,F_{pp}^0)=-\frac{b(t)pF_{pp}^0}{\sigma^2(t)}<\bar u(t)
 \qquad(0<p\le p_0).
\]
Thus
\[
 -F_t^0=\frac{b(t)^2}{2\sigma(t)^2}p^2F_{pp}^0,\qquad F^0(T,p)=p^2/2\quad(0<p<p_0).
\]
Subtract the solution $F^{\rm free}=e^{\Theta(t)}p^2/2$ and set
$e=F^0-F^{\rm free}$. Then
\[
 -e_t=\frac{b(t)^2}{2\sigma^2(t)}p^2e_{pp},\qquad
 e(T,p)=0,\qquad e(t,p_0)=\chi(t).
\]
From \eqref{V^0bound}, we have the conjugate bounds $p^2/2\le F^0\le e^{\Theta(t)}p^2/2$, which give a continuous
zero trace at $p=0$; $\chi$ is bounded, continuous, and $\chi(T)=0$.

Under $\vartheta=\Theta(t)/2$ and $z=\log(p_0/p)$, the function
$E(\vartheta,z)=e(t,p)$ satisfies the half-line problem
\[
 E_\vartheta=E_{zz}+E_z,\quad E(0,z)=0,\quad
 E(\vartheta,0)=\widetilde\chi(\vartheta),
\]
where $\widetilde\chi(\Theta(t)/2)=\chi(t)$. The Dirichlet representation
and uniqueness for bounded solutions \cite{Cannon1984} give
\[
 E(\vartheta,z)=\int_0^\vartheta
 \frac{z}{2\sqrt\pi r^{3/2}}
 e^{-z^2/(4r)-z/2-r/4}\widetilde\chi(\vartheta-r)\dd r.
\]
For each integer $k\ge0$, direct differentiation gives, for $z\ge\log2$,
\[
 \sup_{0\le\vartheta\le S}|\partial_z^kE(\vartheta,z)|
 \le C_k e^{-z^2/(16S)},
\]
where $S=\Theta(0)/2$.
This also justifies differentiation under the integral without
differentiating $\widetilde\chi$.
As $\partial_p=-p^{-1}\partial_z$,
\[
 \partial_p^ke=(-1)^kp^{-k}\prod_{j=0}^{k-1}(\partial_z+j)E,
\]
and exponential decay in $z^2$ dominates every power of $p^{-1}=e^z/p_0$.
Consequently, for all $N\ge1$ and $k\ge0$,
\begin{equation}\label{eq:flat-error}
 \sup_{0\le t\le T}|\partial_p^ke(t,p)|\le C_{N,k}p^N
 \qquad(0<p\le p_0/2).
\end{equation}
The terminal derivatives are those of the polynomial datum.

We now return to the state variable $x$. For $p=V_x^0(t,x)$,
\[
 \begin{gathered}
 x=F_p^0(t,p)=e^{\Theta(t)}p+e_p(t,p),\\
 e^{-\Theta(0)}x\le p\le x,\qquad
 \partial_x=\frac{1}{F_{pp}^0(t,p)}\partial_p.
 \end{gathered}
\]
Since $F_{pp}^0=e^{\Theta(t)}+e_{pp}\ge1$, repeated application of
this differential identity and \eqref{eq:flat-error} gives
\[
 \partial_x^j\!\left[(\partial_p^ke)(t,V_x^0(t,x))\right]=O(x^N)
 \qquad(j,k\ge0,\ N\ge1).
\]
In particular, $p=e^{-\Theta(t)}x+O(x^N)$ for every $N$.
The Legendre identities give
\[
 \begin{aligned}
 V^0(t,x)-\tfrac12e^{-\Theta(t)}x^2
 &=-e(t,p)-\tfrac12e^{-\Theta(t)}e_p(t,p)^2,\\
 V_t^0(t,x)&=\frac{b(t)^2}{2\sigma^2(t)}p^2F_{pp}^0(t,p).
 \end{aligned}
\]
Together with \eqref{eq:flat-error}, these identities prove
\eqref{eq:origin-asymptotics}, including all spatial derivatives.
For sufficiently small $x>0$, the control is interior and
\[
 \begin{aligned}
 u^*(t,x)&=-\frac{b(t)}{\sigma^2(t)}
       \bigl[x+p e_{pp}(t,p)-e_p(t,p)\bigr],\\
 u_x^*(t,x)&=-\frac{b(t)}{\sigma^2(t)}
       \left[1+\frac{p e_{ppp}(t,p)}{F_{pp}^0(t,p)}\right].
 \end{aligned}
\]
Thus \eqref{eq:flat-error} also yields \eqref{eq:feedback-origin}.
\end{proof}

\subsubsection{Optimal feedback control and state trajectories}\label{sec:feedback}
We now characterize the optimal feedback control and the corresponding state trajectories.
\begin{thm}\label{thm:one-sided}
In case (E) of Assumption~\ref{ass:coeff}, the following statements hold.
\begin{enumerate}[label=(\roman*),leftmargin=*,itemsep=5pt]
\item The value function $V^0$ belongs to
$C^{1,2}([0,T)\times(0,\infty))$ and solves \eqref{eq:controlled-hjb} there.
For every $t\in[0,T]$, $V^0(t,\cdot)$ is continuously differentiable
across $x=0$ and equals $x^2/2$ for $x\le0$. For $t<T$, its
one-sided second derivatives at zero differ:
\[
 V_{xx}^0(t,0-)=1,\qquad V_{xx}^0(t,0+)=e^{-\Theta(t)}<1.
\]

\item The optimal feedback control is
\begin{equation}\label{eq:feedback-one}
	u^*(t,x)=
	\begin{cases}
		0,&x\le0,\\
		u^\circ(t,V_x^0(t,x),V_{xx}^0(t,x)),&0<x<s_{\bar u}(t),\\
		{\bar u}(t),&x\ge s_{\bar u}(t),
	\end{cases}
\end{equation}
where $u^\circ$ is defined in \eqref{eq:hamiltonian-minimizer} and
$s_{\bar u}$ is the continuous positive curve uniquely determined by
\begin{equation}\label{eq:one-sided-root}
 u^\circ(t,V_x^0(t,s_{\bar u}(t)),V_{xx}^0(t,s_{\bar u}(t)))
 =\bar u(t)\quad(0\le t<T).
\end{equation}

\item For every initial condition $(t,x)$ with $t<T$, the state
$X^{u^*}$ under \eqref{eq:feedback-one} remains strictly positive if $x>0$:
\[
 \mathbb P\{X_s^{u^*}>0\text{ for every }s\in[t,T]\}=1.
\]
If $x\le0$, then $X_s^{u^*}=x$ for all $s\in[t,T]$ almost surely.
\end{enumerate}
\end{thm}

\begin{proof}

The assertions about $V^0$ follow from Propositions~\ref{prop:convexity},
\ref{prop:value-limit}, \ref{prop:full-derivative-convergence}, and \ref{prop:origin}.
By Lemma~\ref{lem:inverse-limit},
$x\mapsto u^\circ(t,V_x^0(t,x),V_{xx}^0(t,x))$ increases continuously
from zero to infinity. Its unique crossing of $\bar u(t)$
gives \eqref{eq:one-sided-root}, and \eqref{eq:limiting-ratio-order} yields
\begin{equation}\label{eq:curve-bounds}
 e^{-\Theta(t)}\frac{-\sigma^2(t)\bar u(t)}{b(t)}
 \le s_{\bar u}(t)\le
 e^{\Theta(t)}\frac{-\sigma^2(t)\bar u(t)}{b(t)}.
\end{equation}
The continuity of $s_{\bar u}(t)$ follows as in Theorem~\ref{thm:three-regions}; \eqref{eq:curve-bounds}
and $\Theta(T)=0$ give the continuous terminal extension
$s_{\bar u}(T)=-\sigma^2(T)\bar u(T)/b(T)$.
The feedback control \eqref{eq:one-sided-candidate} therefore has the form
\eqref{eq:feedback-one}.

Lemma~\ref{lem:inverse-limit} gives a locally Lipschitz feedback control
away from zero, and Proposition~\ref{prop:origin} gives the same property
at zero. These local Lipschitz properties and boundedness of $u^*$
give a unique strong solution $X^{u^*}$,
without explosion, continuously extended to $T$. 
For $x\le0$, the constant process solves the equation and attains
$V^0(t,x)=x^2/2$.
For $x>0$, let $\zeta$ be its first hit of zero. Before $\zeta$,
\[
 0\le k(s):=u^*(s,X^{u^*}_s)/X^{u^*}_s
 \le e^{\Theta(0)}\max_{[0,T]}\frac{|b|}{\sigma^2},
\]
and
\[
 X^{u^*}_s=x\exp\left\{\int_t^s(b(r)k(r)-\tfrac12\sigma(r)^2k(r)^2)\dd r
                    +\int_t^s\sigma(r)k(r)\dd W_r\right\}.
\]
The bounded integrands have finite continuous integrals through $T$;
hence the right side has a positive limit at any $\zeta\le T$, a
contradiction. By \eqref{lip} and $V_x^0(s,0)=0$,
$|V_x^0(s,y)|\le |y|$. Boundedness of $\sigma,u^*$ and
\eqref{eq:common-path-moments} therefore give
\[
 \E\int_t^T\!\left|\sigma(s)u^*(s,X_s^{u^*})
 V_x^0(s,X_s^{u^*})\right|^2\dd s<\infty.
\]
For each $t<r<T$, It\^o's formula and the minimizing property of $u^*$
then imply
\[
 \E V^0(r,X_r^{u^*})=V^0(t,x).
\]
Since $0\le V^0(r,X_r^{u^*})\le\frac12\sup_{t\le s\le T}|X_s^{u^*}|^2$,
dominated convergence as $r\uparrow T$ gives
$V^0(t,x)=\frac12\E[(X_T^{u^*})^2]$. Thus $u^*$ is optimal.
\end{proof}

\begin{rem}\label{rem:switching-convergence}
The threshold curves of the approximating problems satisfy
\[
 \sup_{[0,T]}|s_-^\epsilon|\to0,\qquad
 \sup_{t\in J}|s_+^\epsilon(t)-s_{\bar u}(t)|\to0
 \quad(J\subset[0,T)\text{ compact}).
\]
For the upper curves,
$u^\circ(t,V_x^\epsilon,V_{xx}^\epsilon)\to u^\circ(t,V_x^0,V_{xx}^0)$
uniformly on
compact subsets of $[0,T)\times(0,\infty)$ by
Proposition~\ref{prop:full-derivative-convergence}, preserving the strict inequalities at
$s_{\bar u}(t)\pm h$, uniformly on $J$.
For the lower curves, the threshold equation gives
$0<V_x^\epsilon(t,s_-^\epsilon(t))\le C\epsilon$, so, by
Lemma~\ref{lem:inverse-limit},
\[
 \sup_{[0,T]}|s_-^\epsilon|
 \le\sup_{[0,T]}|\cI^\epsilon(t,0)-\cI^0(t,0)|
       +Ce^{\Theta(0)}\epsilon\to0.
\]
\end{rem}

\subsection{\texorpdfstring{Case (S) $\mathbf{\underline u(t)<0<\bar u(t)}$}{Case (S): zero strictly inside the control interval}}\label{sec:gluing}
The one-sided results now determine the value function on each half-line.
The derivative limits at zero will justify joining the two branches.
Throughout this subsection, assume (S) in Assumption~\ref{ass:coeff}
with control interval $[{\underline u},{\bar u}]$.
Write $V_{\bar u}$ and $V_{-\underline u}$ for the value functions with control
intervals $[0,\bar u(s)]$ and $[0,-\underline u(s)]$, respectively,
and the same coefficients $b,\sigma$.
Let $s_{\bar u}$ and $s_{-\underline u}$ be the threshold curves in
Theorem~\ref{thm:one-sided} for these two intervals, and set
\[
 s_+(t)=s_{\bar u}(t)>0,\qquad
 s_-(t)=-s_{-\underline u}(t)<0.
\]
Define
\begin{equation}\label{eq:glued-value}
 w(t,x)=
 \begin{cases}
 V_{\bar u}(t,x),&x>0,\\
 0,&x=0,\\
 V_{-\underline u}(t,-x),&x<0.
 \end{cases}
\end{equation}
The reflection uses both $X\mapsto-X$ and $u\mapsto-u$, which preserves \eqref{eq:controlled-value-definition} and the quadratic terminal loss.

\begin{thm}\label{thm:two-sided}
In case (S) of Assumption~\ref{ass:coeff}, the following statements hold.
\begin{enumerate}[label=(\roman*),leftmargin=*,itemsep=5pt]
\item The value function $V$ equals $w$ in \eqref{eq:glued-value}.
It belongs to \(C^{1,2}([0,T)\times\R)\), solves
\eqref{eq:controlled-hjb}, and has quadratic growth.
There is \(a>0\) such that \(V(t,\cdot)\in C^\infty(-a,a)\)
for every \(t\in[0,T]\), and
\begin{equation}\label{eq:two-sided-zero-jets}
 \begin{gathered}
 V(t,0)=V_x(t,0)=V_t(t,0)=0,\qquad
 V_{xx}(t,0)=e^{-\Theta(t)},\\
 \partial_x^j V(t,0)=0\quad(j\ge3).
 \end{gathered}
\end{equation}

\item The optimal feedback control is
\[
 u^*(t,x)=
 \begin{cases}
 \underline u(t),&x\le s_-(t),\\
 u^\circ(t,V_x(t,x),V_{xx}(t,x)),&s_-(t)<x<0,\\
 0,&x=0,\\
 u^\circ(t,V_x(t,x),V_{xx}(t,x)),&0<x<s_+(t),\\
 \bar u(t),&x\ge s_+(t).
 \end{cases}
\]
\end{enumerate}
\end{thm}
\begin{proof}

Proposition~\ref{prop:origin} gives $w\in C^{1,2}$,
\eqref{eq:two-sided-zero-jets}, and the claimed spatial smoothness.
For $x>0$, $w_x,w_{xx}>0$, so every $u<0$ gives
$\sigma^2u^2w_{xx}/2+buw_x>0$, whereas $u=0$ gives zero.
The full Hamiltonian therefore reduces to the $[0,\bar u]$ problem.
Reflection gives the negative branch, and at zero the unique minimizer
is zero. Hence $w$ solves \eqref{eq:controlled-hjb} with terminal condition
$x^2/2$ and quadratic growth. Proposition~\ref{prop:convexity} identifies
$w=V$. Theorem~\ref{thm:one-sided} gives the displayed feedback control,
which is continuous and strictly increasing from $\underline u(t)$ to
$\bar u(t)$ on $[s_-(t),s_+(t)]$. The curves $s_-,s_+$ are continuous,
and \eqref{eq:curve-bounds} gives
\begin{equation}\label{eq:gap}
 s_+(t)-s_-(t)\ge
 e^{-\Theta(t)}\frac{\sigma^2(t)(\bar u(t)-\underline u(t))}{-b(t)}>0.
\end{equation}
For each initial condition $(t,x)$ with $t<T$, the one-sided state
solutions and their reflections give a unique strong solution under
$u^*$ that attains $V(t,x)$. The state remains positive for $x>0$,
negative for $x<0$, and zero for $x=0$.
\end{proof}

\begin{rem}\label{rem:zero-regularity}
For $[0,\bar u]$, \eqref{eq:frozen} and Proposition~\ref{prop:origin} give
\[
 V_{xx}^0(t,0-)=1,\qquad V_{xx}^0(t,0+)=e^{-\Theta(t)}<1\quad(t<T).
\]
Thus $V^0$ is $C^1$ but not twice differentiable at zero.
Continuous $V_{xx}^\epsilon$ cannot converge uniformly across these
distinct traces, although \eqref{eq:value-limit}--\eqref{eq:first-derivative-limit}
hold across zero. The right trace requires the separate estimate
\eqref{eq:flat-error}; it does not follow by interchanging the limits
$\epsilon\downarrow0$ and $x\downarrow0$.
For $\underline u<0<\bar u$, both second-derivative traces instead equal
$e^{-\Theta(t)}$, and all higher spatial derivatives match.
\end{rem}
The positive branch is independent of $\underline u$, and the negative
branch of $\bar u$. If $-\underline u=\bar u$, $V$ is even, $u^*$ is odd,
and $s_-=-s_+$. Simultaneous reflection of state and control treats
intervals lying below zero, completing the classification.

\begin{rem}\label{rem:unbounded}
For $[\underline u(t),\infty)$ with square-integrable controls, the value functions
for $[\underline u(t),n]$ decrease to the unbounded-control value function.
Indeed, truncation $u^n=\min\{u,n\}$ gives
\[
 \|X_T^{u^n}-X_T^u\|_2
 \le C\left(\E\int_t^T|u^n(s)-u(s)|^2\dd s\right)^{1/2}\to0,
\]
and hence convergence of costs. For the cone $[0,\infty)$,
\[
 V(t,x)=\tfrac12x^2\ind_{\{x\le0\}}
       +\tfrac12e^{-\Theta(t)}x^2\ind_{\{x>0\}},\qquad
 u^*(t,x)=-b(t)x^+/\sigma^2(t).
\]
Jensen's inequality proves the first branch; \eqref{eq:difference-energy}
and its equality case prove the second. The state process under this feedback control is a geometric Brownian motion,
which verifies admissibility.
\end{rem}

\section{Uncontrolled diffusion}\label{sec:additive}
We now let the control enter only the drift. Unlike the symmetric
setting of \cite{ChenEtAl2023}, the control interval $[\underline u(s),\bar u(s)]$ need not be centered at zero;
related bang--bang controls occur in \cite{Benes1976,DavisClark1979}.
Taking $a=c=\sigma=0$ and $d=0$ in \eqref{eq:affine-state} gives
\begin{equation}\label{eq:additive-value-definition}
 \begin{aligned}
 \dd X_s^u&=b(s)u(s)\dd s+\gamma(s)\dd W_s,\qquad X_t^u=x,\\
 V(t,x)&=\inf_{u\in\mathcal U[t,T]}
 \frac12\E\bigl[(X_T^u)^2\mid X_t^u=x\bigr].
 \end{aligned}
\end{equation}
Here admissibility is as in Definition~\ref{def:admissible}.
\begin{assum}\label{ass:additive}
For some $\eta_0\in(0,1)$, $b,\gamma,\underline u,\bar u\in
C^{1+\eta_0/2}[0,T]$, with $b(s)<0$, $|\gamma(s)|>0$ and $\underline u(s)<\bar u(s)$ for any $s\in [0,T]$.
\end{assum}
The associated HJB equation is
\begin{equation}\label{eq:additive-hjb}
 \begin{gathered}
 v_t+\tfrac12\gamma^2(t)v_{xx}
 +b(t)\underline u(t)v_x+b(t)(\bar u(t)-\underline u(t))(v_x)^+=0,\\
 v(T,x)=x^2/2.
 \end{gathered}
\end{equation}
\begin{thm}\label{thm:additive-single}
Under Assumption~\ref{ass:additive}, the following statements hold.
\begin{enumerate}[label=(\roman*),leftmargin=*,itemsep=5pt]
\item For some $0<\bar\eta<\eta_0$,
\begin{equation}\label{regularity}
	V\in C_{\rm loc}^{1+\bar\eta/2,\,2+\bar\eta}([0,T)\times\mathbb R).
\end{equation} 
For constants $0<c_T<C_T<\infty$ independent of $x$,
\begin{equation}\label{eq:additive-second-bounds}
c_T\le V_{xx}(t,x)\le C_T\qquad(0\le t<T).
\end{equation}

\item Any Borel feedback control satisfying
\begin{equation}\label{eq:additive-optimal-feedback}
 u^*(t,x)\in
 \begin{cases}
 \{\underline u(t)\},&x<s_{\rm u}(t),\\
 [\underline u(t),\bar u(t)],&x=s_{\rm u}(t),\\
 \{\bar u(t)\},&x>s_{\rm u}(t)
 \end{cases}
\end{equation}
is admissible and optimal, where the threshold curve
$s_{\rm u}\in C^{2+\eta_0/2}[0,T]$ is given by
\[
 s_{\rm u}(t)=-\frac12\int_t^T b(r)
                   [\underline u(r)+\bar u(r)]\dd r.
\]
\end{enumerate}
\end{thm}

\begin{proof}
The HJB equation \eqref{eq:additive-hjb} is uniformly parabolic with a
nonlinearity uniformly Lipschitz in $v_x$. Semilinear parabolic theory
\cite{Lieberman1996} gives a unique classical solution $v$ with quadratic
growth, the local H\"older regularity in \eqref{regularity}, and a spatial
derivative of at most linear growth. Dynamic programming and viscosity
comparison \cite[Chapters IV--V]{FlemingSoner2006} identify $v$ with
the value function $V$.

For $h>0$, set $d_h(t,x)=V_x(t,x+h)-V_x(t,x)$. Differentiating
\eqref{eq:additive-hjb} once and subtracting its spatial translates gives,
in distributions,
\[
 -(d_h)_t=\tfrac12\gamma^2(d_h)_{xx}
 +\partial_x\!\left[b\bigl(\underline u+(\bar u-\underline u)c_h\bigr)d_h\right],
 \qquad d_h(T,x)=h,
\]
where $c_h$ is the secant slope of $r\mapsto r^+$ between
$V_x(t,x+h)$ and $V_x(t,x)$, taken to be zero when these agree.
Since $0\le c_h\le1$,
\[
 \left|b\bigl(\underline u+(\bar u-\underline u)c_h\bigr)\right|
 \le\max_{[0,T]}\bigl(|b|\max\{|\underline u|,|\bar u|\}\bigr).
\]
This bound is independent of $h$. Uniform ellipticity and this bound
imply that the fundamental solution $G_h$ of the equation for $d_h$
satisfies two-sided Gaussian estimates with constants independent of $h$
\cite{Aronson1968}. The integral representation for the constant terminal
datum $h$, together with these estimates, gives
\[
 c_T h\le d_h(t,x)=h\int_{\R}G_h(t,x;T,y)\dd y\le C_T h,
\]
where $c_T,C_T>0$ are independent of $h,t,x$.
Dividing by $h$ and letting $h\downarrow0$ proves
\eqref{eq:additive-second-bounds}. Hence $V_x(t,\cdot)$ is strictly
increasing from $-\infty$ to $\infty$ and has exactly one zero.

Since $2s_{\rm u}'=b(\underline u+\bar u)$,
$V(t,2s_{\rm u}(t)-x)$ satisfies \eqref{eq:additive-hjb} with the same
terminal condition as $V$. Uniqueness gives reflection symmetry, so
$V_x(t,s_{\rm u}(t))=0$. Minimizing the Hamiltonian yields
\eqref{eq:additive-optimal-feedback}. By \cite{Veretennikov1981}, the state equation in
\eqref{eq:additive-value-definition}, with $u^*(t,x)$ as given in
\eqref{eq:additive-optimal-feedback}, admits a unique strong solution, and hence $u^*$ is admissible.
The It\^o argument in the proof of Theorem~\ref{thm:three-regions},
using boundedness of the state coefficients and linear growth of $V_x$,
gives $V(t,x)=\E[(X_T^{u^*})^2]/2$. Thus $u^*$ is optimal.
\end{proof}

The threshold curve is independent of $\gamma$ and is the midpoint of
the deterministic zero-cost interval described below.
\begin{example}[The deterministic problem]\label{prop:deterministic}
For $\gamma=0$, the terminal states attainable in
\eqref{eq:additive-value-definition} fill
\[
 \left[x+\int_t^T b(r)\bar u(r)\dd r,\,
       x+\int_t^T b(r)\underline u(r)\dd r\right].
\]
Consequently,
\[
 V^0(t,x)=\frac12\left[
 \left(x+\int_t^T b(r)\bar u(r)\dd r\right)_+^2+
 \left(-x-\int_t^T b(r)\underline u(r)\dd r\right)_+^2\right].
\]
For $x$ in the zero-cost interval
$[-\int_t^T b(r)\underline u(r)\dd r,
  -\int_t^T b(r)\bar u(r)\dd r]$,
any admissible control may be used until the first boundary hit,
then the corresponding endpoint control keeps the state on that
boundary. The terminal loss is zero, and optimal controls are generally
nonunique. Outside this interval, the optimal control is
$\underline u$ on the left and $\bar u$ on the right.
\end{example}

\section{The affine model}\label{sec:affine-reduction}
For \eqref{eq:affine-state}, assume $b$ has a fixed nonzero sign;
reflection of state and target permits $b<0$.
Set $\phi(s)=\exp(\int_s^T a(r)\dd r)$.
If $\sigma$ is nowhere zero, define
\[
 \begin{gathered}
 \psi(s)=d-\int_s^T\phi(r)[c(r)-b(r)\gamma(r)/\sigma(r)]\dd r,\\
 \widetilde X_s^q=\phi(s)X_s^u-\psi(s),\qquad q(s)=u(s)+\gamma(s)/\sigma(s).
 \end{gathered}
\]
It\^o's formula gives
\[
 \dd\widetilde X_s^q=\phi(s)b(s)q(s)\dd s+\phi(s)\sigma(s)q(s)\dd W_s,
 \qquad\widetilde X_T^q=X_T^u-d,
\]
with $q(s)\in[\underline u(s)+\gamma(s)/\sigma(s),
\bar u(s)+\gamma(s)/\sigma(s)]$. These invertible changes preserve
admissibility and cost. If the transformed coefficients and endpoints
satisfy Assumption~\ref{ass:coeff}, the preceding results apply.
For the resulting homogeneous value function $\widetilde V$, feedback control $q^*$
and curves $s_i$ (with any state--control reflection undone),
\[
 \begin{aligned}
 V(t,x)&=\widetilde V(t,\phi(t)x-\psi(t)),\\
 u^*(t,x)&=q^*(t,\phi(t)x-\psi(t))-\frac{\gamma(t)}{\sigma(t)},\qquad
 x_i(t)=\frac{s_i(t)+\psi(t)}{\phi(t)}.
 \end{aligned}
\]
When the diffusion-cancelling control is admissible, the degenerate
curve is explicitly
\[
 \Gamma(t)=\frac{\psi(t)}{\phi(t)},\qquad
 \Gamma'(t)=a(t)\Gamma(t)+c(t)-\frac{b(t)\gamma(t)}{\sigma(t)}.
\]
In case (E), $\Gamma$ is the boundary of the region where the optimal
diffusion vanishes; in case (S), the optimal diffusion vanishes only on
$\Gamma$. In both cases, optimal states starting on it follow it with
$u^*=-\gamma/\sigma$; states starting off it cannot reach it by time $T$.

If $\sigma\equiv0$, instead take
$\psi(s)=d-\int_s^T\phi(r)c(r)\dd r$ and leave $u$ unchanged.
Then
\[
 \dd\widetilde X_s^u=\phi(s)b(s)u(s)\dd s+
 \phi(s)\gamma(s)\dd W_s,\qquad \widetilde X_T^u=X_T^u-d.
\]
Under Assumption~\ref{ass:additive} for these transformed coefficients,
Theorem~\ref{thm:additive-single} gives the explicit threshold curve
$[s_{\rm u}(t)+\psi(t)]/\phi(t)$ and the two endpoint controls.

\section{Numerical examples}\label{sec:numerics}
We first compare the optimal feedback control with direct projection
and illustrate the effect of the control interval. We then examine how
additional terms in the dynamics and cost change the control regions.

\subsection{Numerical comparison}\label{sec:numerical-comparison}
\begin{figure}[!htbp]
\centering
\includegraphics[width=.92\textwidth]{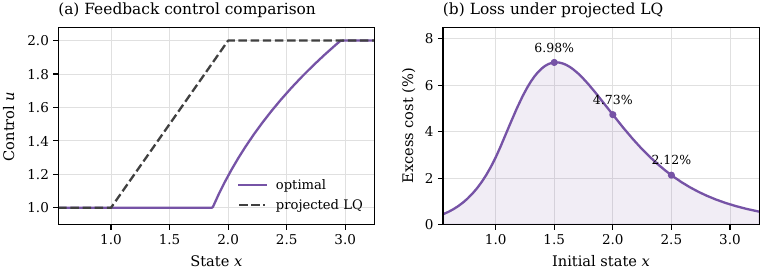}\par\smallskip
\includegraphics[width=.45\textwidth]{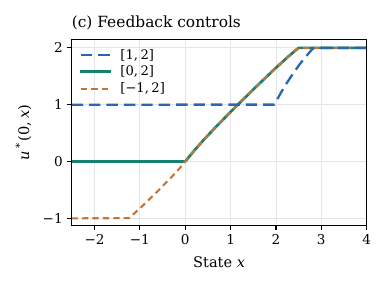}\hspace{.02\textwidth}
\includegraphics[width=.45\textwidth]{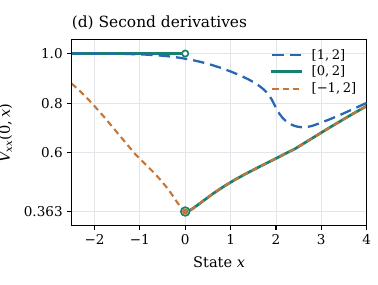}
\caption{At $t=0$: (a)--(b) optimal and projected LQ feedback controls
and the relative cost increase $100[J(0,x;u^{\rm proj})/V(0,x)-1]\%$
for \eqref{eq:controlled-benchmark}; (c)--(d) feedback controls and
second derivatives for the three control intervals. Open markers indicate the
second-derivative traces at zero for $[0,2]$; the filled marker gives
$V_{xx}(0,0)$ for $[-1,2]$.}
\label{fig:controlled}
\end{figure}

For Figure~\ref{fig:controlled}(a)--(b), consider the terminal cost
$(X_T^u)^2/2$ and the model
\begin{equation}\label{eq:controlled-benchmark}
	\dd X_s^u=-u(s)\dd s+u(s)\dd W_s,\qquad X_t^u=x,
	\qquad u(s)\in[1,2],\quad T=1.
\end{equation}

The unconstrained LQ feedback control is $u_{\rm LQ}(x)=x$; its
projection is
\begin{equation}\label{eq:direct-projection}
	u^{\rm proj}(x)=\Proj_{[1,2]}x,
\end{equation}
whereas the optimal constrained feedback control is
\[
 u^*(t,x)=\Proj_{[1,2]}\frac{V_x(t,x)}{V_{xx}(t,x)}.
\]
At $t=0$, the computed optimal feedback control leaves the lower bound
at $x=1.8672$ and reaches the upper bound at $x=2.9610$; the projected
control in \eqref{eq:direct-projection} does so at $x=1$ and $x=2$.
At initial states $1.5,2,2.5$, projection increases the expected
terminal cost by approximately $6.98\%,4.73\%,2.12\%$, respectively;
see Figure~\ref{fig:controlled}(a)--(b).

For Figure~\ref{fig:controlled}(c)--(d), consider the same terminal
cost $(X_T^u)^2/2$ and the model
\[
\dd X_s^u=-u(s)\dd s+(1+1.5s-2s^2)u(s)\dd W_s,
\qquad X_t^u=x,\quad T=1,
\]
with the control interval taken to be $[1,2]$, $[0,2]$, or $[-1,2]$.
Panels (c) and (d) compare the feedback controls and the second
derivatives of the value functions at $t=0$, respectively.
The value functions for $[0,2]$ and $[-1,2]$ agree on $x>0$ by
Theorem~\ref{thm:two-sided}. Their left and right second-derivative traces
at zero are respectively $(1,e^{-\Theta(0)})$ and
$(e^{-\Theta(0)},e^{-\Theta(0)})$, where
$e^{-\Theta(0)}\approx0.363$, illustrating
Remark~\ref{rem:zero-regularity}.

\FloatBarrier
\subsection{Effects of additional LQ terms}\label{sec:extensions}

We now add a state term to the diffusion or a quadratic running cost.
For controls $u(s)\in[-1,1]$, consider
\begin{equation}\label{eq:running-extension}
 \begin{gathered}
  \dd X_s^u=-u(s)\dd s+
  \bigl(C(s)X_s^u+\sigma(s)u(s)\bigr)\dd W_s,
  \qquad X_t^u=x,\\
  J(t,x;u)=\frac12\E\!\left[(X_T^u)^2+
  \int_t^T\bigl(Q(s)(X_s^u)^2+R(s)u(s)^2\bigr)\dd s
  \,\middle|\,X_t^u=x\right].
 \end{gathered}
\end{equation}
\begin{figure}[!htb]
\centering
\includegraphics[width=.88\textwidth]{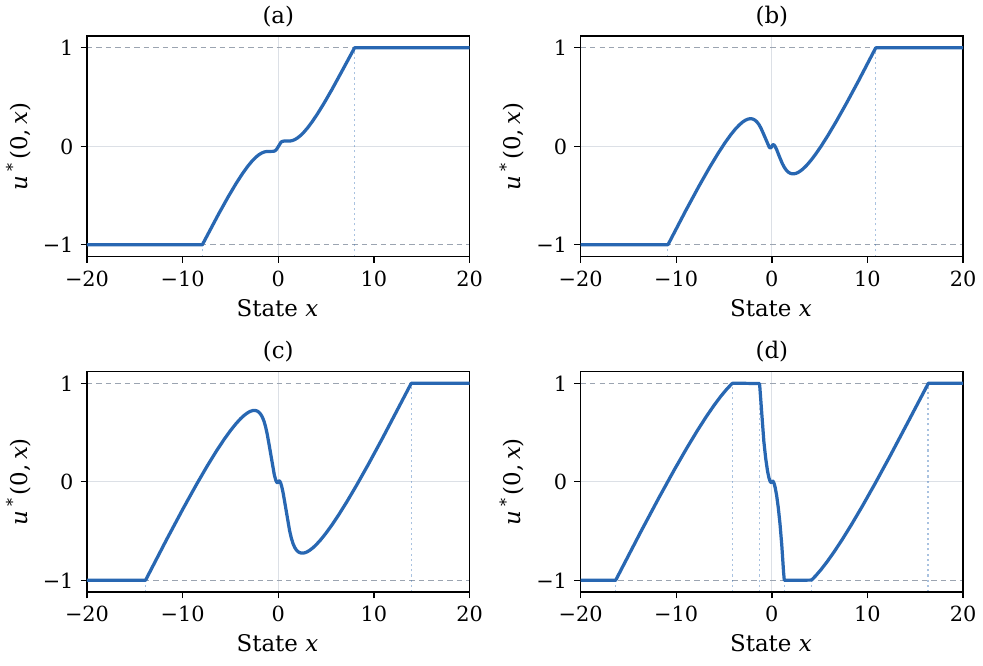}
\caption{Feedback controls with a state term in the diffusion.
Dashed horizontal lines indicate the control bounds.}
\label{fig:extensions}
\end{figure}

\begin{figure}[!htb]
\centering
\includegraphics[width=.88\textwidth]{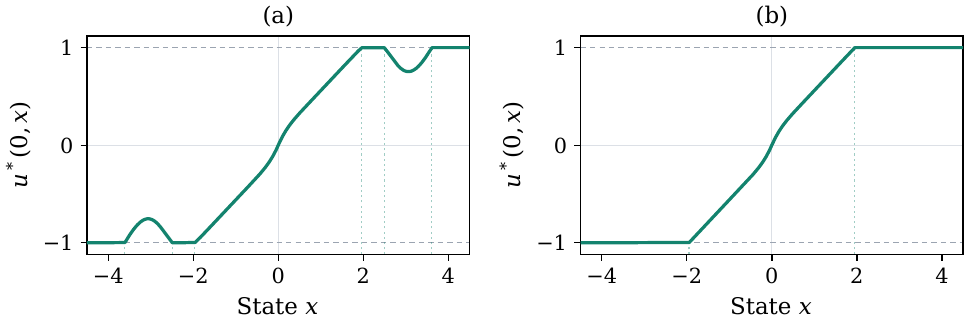}
\caption{Feedback controls with a quadratic state running cost.}
\label{fig:state-cost-series}
\end{figure}

\begin{figure}[!htb]
\centering
\includegraphics[width=.88\textwidth]{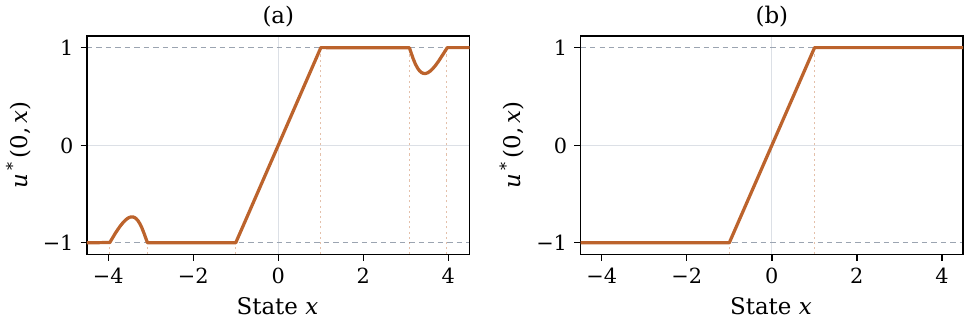}
\caption{Feedback controls with a quadratic control running cost.}
\label{fig:control-cost-series}
\end{figure}

Admissibility is understood as in Definition~\ref{def:admissible} for
this state equation. Each example adds only one of the three terms
represented by $C$, $Q$, and $R$.
Figures~\ref{fig:extensions}--\ref{fig:control-cost-series} show the
computed feedback controls at $t=0$ on both sides of the origin.
We use implicit finite differences with iterative updates of the
minimizing control, in the state variable for the state running cost
and in the marginal variable $p=V_x$ for the other two extensions.
For the state-diffusion examples, we also compare with a discretization
in the state variable.

Figure~\ref{fig:extensions} takes $C(s)=0.8-s$, $\sigma=1$, and
$Q=R=0$, with $T=1,1.5,2,3$ in panels (a)--(d), respectively.
For $T=1$, the feedback control is nonnegative on $x>0$.
For $T=1.5$ and $T=2$, the feedback control becomes negative on part
of the positive half-line. For $T=3$, it reaches the lower endpoint
$-1$, returns to the interior of $[-1,1]$, and eventually reaches
$1$ as the state increases.

For the running-cost examples in Figures~\ref{fig:state-cost-series}
and~\ref{fig:control-cost-series}, take $T=3$, $C=0$, and
\[
 \sigma^2(s)=0.01+0.99e^{-10s}.
\]
Figure~\ref{fig:state-cost-series} sets $R=0$ and uses the constant
weights $Q=0.1,0.3$ in panels (a) and (b), respectively.
For $Q=0.1$, the feedback control on $x>0$ reaches $1$, returns to the
interior, and reaches $1$ again. For $Q=0.3$, it remains at $1$ once
the upper bound is reached.

Figure~\ref{fig:control-cost-series} sets $Q=0$ and takes
\[
 R(s)=r(1-e^{-10s}),\qquad r=0.3,0.6,
\]
in panels (a) and (b), respectively. For $r=0.3$, the feedback control
on $x>0$ returns to the interior after reaching $1$, and then reaches
$1$ again. For $r=0.6$, it remains at the upper bound once it is reached.

Odd symmetry gives the corresponding behavior on $x<0$ in all three
figures. These patterns persist under mesh refinement and show that
simple, smooth coefficients can produce separated state intervals on
which the feedback control equals the same endpoint.

\FloatBarrier
\section*{Funding}
This work was supported in part by the National Natural Science Foundation
of China (NSFC) under Grant Nos.~12271274 and~12571514.

\section*{Acknowledgments}
The authors used ChatGPT and Codex (OpenAI) to assist with language
editing and literature searches.
The authors assume responsibility for all content.

\appendix
\Needspace{6\baselineskip}
\section{Proof of Lemma~\ref{lem:inverse-regularity}}\label{app:inverse-regularity}
\begin{proof}
Take $K'=[t_0,t_1]\times[p'_0,p'_1]\subset K=[t_0,t_2]\times[p_0,p_1]$,
where $0\le t_0<t_1<t_2<T$ and $p_0<p'_0<p'_1<p_1$.
Put $Y_h=[F(t,p+h)-F(t,p)]/h$ for sufficiently small $h$.
For $R_0=F_{pp}(t,p)$, $R_1=F_{pp}(t,p+h)$, subtraction gives
\[
 -(Y_h)_t=A_h(Y_h)_{pp}+B_h,
\]
where
\[
 (A_h,B_h)=\int_0^1(\cM_r,\cM_p)
 (t,p+\lambda h,(1-\lambda)R_0+\lambda R_1)\dd\lambda.
\]
In case (N),  on a slightly larger
rectangle containing the shifts of $K$,
\[
 0<\frac{\min_{[0,T]}(\sigma^2\underline u^2)}{2e^{2\Theta(0)}}
 \le A_h\le\frac{\max_{[0,T]}(\sigma^2\bar u^2)}{2}.
\]
By \eqref{lip},
\[
 |\cI(t,p)-\cI(s,p)|
 \le e^{\Theta(0)}|V_x(t,\cI(s,p))-V_x(s,\cI(s,p))|.
\]
Together with spatial Lipschitz continuity of $\cI$ and the regularity
of $V$ in Proposition~\ref{lem:noncancelling-regularity}, this gives a common parabolic H\"older modulus for
$\cI$ and $F_{pp}=1/V_{xx}(t,\cI)$.
The formulas \eqref{eq:dual-derivatives} have locally Lipschitz
dependence on $(p,r)$ and H\"older dependence on time.
Hence, for some $\gamma>0$, independently of $h$,
\[
 \|A_h\|_{C^{\gamma/2,\gamma}(K)}+
 \|B_h\|_{C^{\gamma/2,\gamma}(K)}\le C_K,
 \qquad \|Y_h\|_{L^\infty(K)}\le C_K.
\]
The linear Schauder estimate \cite[Chapter IV]{Lieberman1996} gives
$\|Y_h\|_{C^{1+\gamma/2,2+\gamma}(K')}\le C_{K',K}$.
Since $Y_h\to F_p=\cI$, compactness proves the assertion.
\end{proof}

\section{Proof of Lemma~\ref{lem:noncancelling-order}}
\label{app:noncancelling-order}
\begin{proof}
Lemma~\ref{lem:inverse-regularity} gives continuity of
$\rho_z=p\cI_p+p^2\cI_{pp}$.

Fix $h>0$ and write $w(t,z)=\rho(t,z)-\rho(t,z+h)$.
The continuous extension $\cI_p(T,p)=1$ on $[0,T]\times[0,1]$ gives,
uniformly in $t$,
\[
 e^{-z}[\rho(t,z+h)-\rho(t,z)]
 \longrightarrow(e^h-1)\cI_p(t,0)\ge e^h-1\quad(z\to-\infty).
\]
Thus, for some $z_h$,
\begin{equation}\label{eq:order-left-strip}
 w(t,z)\le-\tfrac12(e^h-1)e^z<0 \quad(z\le z_h,\ 0\le t\le T).
\end{equation}
Subtracting the equations \eqref{eq:rho-pde} at $z$ and $z+h$ gives
\begin{equation}\label{eq:order-translation-equation}
 \begin{gathered}
 -w_t=(a_hw)_{zz}+(a_hw)_z,\qquad w(T,z)=(1-e^h)e^z,\\
 a_h(t,z)=\int_0^1\Phi_\xi(t,\rho(t,z+h)+\lambda w(t,z))\dd\lambda.
 \end{gathered}
\end{equation}
We use a parabolic duality argument, as in the proof of
\cite[Theorem 3.1]{AvelinLukkari2017}.
Fix $t<T$ and $0\le\varphi\in C_c^\infty((z_h,\infty))$.
For large $R$ solve
\begin{equation}\label{eq:translate-adjoint}
 \psi_s=a_h(\psi_{zz}-\psi_z),\quad
 \psi(s,z_h)=\psi(s,R)=0,\quad\psi(t,z)=\varphi(z).
\end{equation}
On each $[t,s_1]\times[z_h,R]$, $s_1<T$, \eqref{eq:rho-class} and
the identity $\Phi_\xi(t,\xi)=\cM_r(t,1,\xi)$, together with
\eqref{eq:dual-derivatives}, make $a_h$ positive and H\"older continuous.
Linear parabolic theory and the maximum principle
\cite[Chapters II and V]{Lieberman1996} give a consistent solution up to $T$,
with $\psi\ge0$ and $\psi_z(s,z_h)\ge0$.
For $t<s<T$, integration by parts in
\eqref{eq:order-translation-equation} gives
\[
 \int_{z_h}^R w(s,z)\psi(s,z)\dd z-
 \int_{z_h}^R w(t,z)\varphi(z)\dd z
 =\int_t^s[(a_hw)\psi_z]_{z_h}^R\dd r.
\]
Indeed, fix $0<\delta<T-s$ and take the time averages
\[
 f^\delta(r,z)=\frac1\delta\int_r^{r+\delta}f(q,z)\dd q,
 \qquad f=w\ \text{or}\ a_hw.
\]
Equation~\eqref{eq:order-translation-equation} implies
\[
 -\partial_rw^\delta=\partial_{zz}(a_hw)^\delta+
 \partial_z(a_hw)^\delta.
\]
Since $\rho_z$ and $\Phi_\xi$ are continuous, so is
\[
 \partial_z(a_hw)=\Phi_\xi(r,\rho(r,z))\rho_z(r,z)
 -\Phi_\xi(r,\rho(r,z+h))\rho_z(r,z+h).
\] The averaged equation therefore gives a continuous
second spatial derivative of $(a_hw)^\delta$.
Multiplication by $\psi$ and two spatial integrations by parts give
\[
 \begin{aligned}
 \left[\int_{z_h}^R w^\delta\psi\dd z\right]_t^s
 &=\int_t^s[(a_hw)^\delta\psi_z]_{z_h}^R\dd r\\
 &\quad+\int_t^s\int_{z_h}^R
 [a_hw^\delta-(a_hw)^\delta](\psi_{zz}-\psi_z)\dd z\dd r,
 \end{aligned}
\]
where we used \eqref{eq:translate-adjoint} and $\psi=0$ at both endpoints.
On this fixed compact rectangle, $w^\delta\to w$ and
$(a_hw)^\delta\to a_hw$ uniformly. Thus the double integral tends to
zero, and $\delta\downarrow0$ proves the stated identity.

For $e^R\ge\max_{[0,T]}(-\sigma^2\bar u/b)$, \eqref{eq:rho-class} implies that
the maximizer in $\cM(r,1,\xi)$ is $\bar u(r)$ at both
$\xi=\rho(r,R)$ and $\xi=\rho(r,R+h)$. Hence
\begin{equation}\label{eq:translate-tail}
 |(a_hw)(r,R)|=\frac{\sigma^2\bar u^2}{2}
 \left|\rho(r,R+h)^{-1}-\rho(r,R)^{-1}\right|\le Ce^{-R}.
\end{equation}
The stationary barrier $1-e^{z-R}$ for \eqref{eq:translate-adjoint}
is at least $1/2$ on $\operatorname{supp}\varphi$ for large $R$.
Therefore
\[
 0\le\psi(s,z)\le2\|\varphi\|_\infty(1-e^{z-R}),\qquad
 -2\|\varphi\|_\infty\le\psi_z(s,R)\le0.
\]
Equations~\eqref{eq:order-left-strip}--\eqref{eq:translate-tail} imply
\[
 \int_{z_h}^R w(t,z)\varphi(z)\dd z
 \le\int_{z_h}^R w(s,z)\psi(s,z)\dd z
       +2C\|\varphi\|_\infty(s-t)e^{-R}.
\]
For fixed $R$, $w(s,\cdot)$ tends uniformly to a strictly negative
terminal value as $s\uparrow T$. Let first $s\uparrow T$ and then
$R\to\infty$ to obtain $\int w(t,z)\varphi(z)\dd z\le0$.
Thus $w\le0$ everywhere. Dividing the translation inequality by $h$
and letting $h\downarrow0$ gives $\rho_z\ge0$.

The argument below requires only \eqref{eq:rho-pde},
\eqref{eq:rho-class}, continuous $\rho_z\ge0$, and that $\Phi_\xi$ be
Lipschitz and bounded above and away from zero on compact subintervals
of $(0,\infty)$, uniformly in time.
Here $\Phi_\xi(t,\xi)=\sigma^2(t)Q(t,1,\xi)^2/(2\xi^2)$;
the projection formula for $Q$ verifies these conditions.
For $h>0$, $g_h=[\rho(t,z+h)-\rho(t,z)]/h\ge0$ solves
\[
 -(g_h)_t=\partial_z\{a_h(g_h)_z+[(a_h)_z+a_h]g_h\},
\]
with $a_h$ as in \eqref{eq:order-translation-equation}. On a fixed compact rectangle enlarged to contain the
small shifts, \eqref{eq:rho-class} bounds the arguments in a compact
$J\subset(0,\infty)$. Since $\Phi_\xi$ is positive and locally Lipschitz,
\[
 0<\lambda_K\le a_h\le\Lambda_K,\qquad
 |(a_h)_z|\le\operatorname{Lip}_J(\Phi_\xi)\sup_K|\rho_z|.
\]
These bounds are independent of $h$. Continuity of $\rho_z$ also
gives local square integrability of $g_h,(g_h)_z$, so the
divergence-form Harnack inequality
\cite[Theorem H, p.~618]{Aronson1968} applies after time reversal.
For $0\le t<t_*<T$ and $z,y\in\R$, a finite Harnack chain gives
$g_h(t_*,y)\le Cg_h(t,z)$ with $C$ independent of small $h$.
At $t=0$ the estimate follows by continuity, with uniform constants.
Letting $h\downarrow0$ gives $\rho_z(t_*,y)\le C\rho_z(t,z)$.
If $\rho_z(t,z)=0$, then $\rho(t_*,\cdot)$ is constant, contradicting
\eqref{eq:rho-class}, since
$\rho(t_*,z_2)-\rho(t_*,z_1)\ge e^{z_2}-e^{\Theta(t_*)+z_1}>0$
when $z_2-z_1>\Theta(t_*)$. Positivity and continuity give the
positive minimum on each compact rectangle.
\end{proof}

\begingroup
\small
\bibliographystyle{siamplain}
\bibliography{references}
\endgroup
\end{document}